\documentclass[11pt]{article}
\usepackage[T1]{fontenc}
\usepackage[utf8]{inputenc}
\usepackage{lmodern,amsmath,amssymb,amsthm,mathtools}
\usepackage[margin=1in]{geometry}
\usepackage{authblk,microtype,enumitem,xurl}
\usepackage[colorlinks=true,linkcolor=blue,citecolor=blue,urlcolor=blue]{hyperref}
\hypersetup{pdftitle={Quasinilpotent and quasidiagonal operators without invariant subspaces on real and complex Hilbert spaces},pdfauthor={Catalin Badea}}
\newtheorem{theorem}{Theorem}[section]
\newtheorem{proposition}[theorem]{Proposition}
\newtheorem{lemma}[theorem]{Lemma}
\newtheorem{corollary}[theorem]{Corollary}
\newtheorem{maintheorem}{Theorem}

\newtheorem*{conjecture*}{Conjecture}
\theoremstyle{definition}
\newtheorem{definition}[theorem]{Definition}
\newtheorem{remark}[theorem]{Remark}

\newcommand{\CC}{\mathbb C}
\newcommand{\RR}{\mathbb R}
\newcommand{\FF}{\mathbb F}
\newcommand{\NN}{\mathbb N}
\newcommand{\Cp}{\CC_+}
\newcommand{\BB}{\mathcal B}
\newcommand{\II}{\mathcal I}
\newcommand{\KK}{\mathcal K}
\newcommand{\QNil}{\mathrm{QNil}}
\newcommand{\Qtriv}{\mathcal Q_{\mathrm{triv}}}
\newcommand{\Ltriv}{\mathcal L_{\mathrm{triv}}}
\newcommand{\cU}{\mathcal U}
\newcommand{\cM}{\mathcal M}
\newcommand{\rl}{\mathrm r}
\newcommand{\norm}[1]{\lVert#1\rVert}
\newcommand{\ip}[2]{\langle#1,#2\rangle}
\newcommand{\ess}{\mathrm{ess}}
\DeclareMathOperator{\ran}{ran}
\DeclareMathOperator{\Lat}{Lat}
\DeclareMathOperator{\re}{Re}
\DeclareMathOperator{\im}{Im}
\newcommand{\doi}[1]{\href{https://doi.org/#1}{\nolinkurl{doi:#1}}}
\numberwithin{equation}{section}
\allowdisplaybreaks
\setlist[enumerate]{itemsep=2pt,topsep=4pt}
\setlist[itemize]{itemsep=2pt,topsep=4pt}
\title{Quasinilpotent and quasidiagonal operators without invariant subspaces on real and complex Hilbert spaces}
\author{Catalin Badea}
\affil{%
Department of Mathematics and Statistics, University of Reading, United Kingdom,\\
and UMR 8524 -- Laboratoire Paul Painlev\'e, Universit\'e de Lille, France\\
\texttt{c.badea@reading.ac.uk} \quad  \texttt{cbadea@univ-lille.fr}\\
\url{https://www.reading.ac.uk/maths-and-stats/staff/catalin-badea}
}
\date{}
\begin{document}
\maketitle

\begin{abstract}
We show that quasinilpotent, quasidiagonal operators without
non-trivial closed invariant subspaces are abundant on Hilbert space.
On a separable infinite-dimensional Hilbert space, real or complex,
every infinite amplification of a nilpotent matrix is a norm limit of
quasinilpotent, quasidiagonal operators whose complexifications have
only trivial closed invariant subspaces. A variant of the construction
yields a quasinilpotent operator on a real Hilbert space which has no
non-trivial closed invariant subspace, while its complexification has
exactly four closed invariant subspaces. Abramovich, Aliprantis,
Sirotkin and Troitsky conjectured that the complexification of an
operator without non-trivial closed invariant subspaces on a real
Banach space has no such subspaces either. We explain why this
conjecture fails, for a simple spectral reason, and the example above
shows that it fails also for quasinilpotent, quasidiagonal operators on Hilbert
space.
\end{abstract}

\noindent\textbf{Mathematics Subject Classification (2020).}
Primary 47A15; Secondary 47A58, 47A66, 47A10, 46L05.

\noindent\textbf{Keywords.} Invariant subspace problem, quasinilpotent
operator, real Hilbert space, complexification, quasidiagonal operator.

\section{Introduction and main results}

This paper concerns bounded linear operators on a separable
infinite-dimensional Hilbert space, real or complex, whose only closed
invariant subspaces are $\{0\}$ and the whole space. On certain Banach
spaces, operators without non-trivial closed invariant subspaces were
constructed by Enflo~\cite{Enflo} and Read~\cite{Read84,Read85}, and a
quasinilpotent example on $\ell^1$ by Read~\cite{Read97}. As noted
in~\cite[Section~3]{AAST}, the parameters in Read's example on
$\ell^1$~\cite{Read85} can be chosen so that it works over both
fields. On Hilbert spaces, and more generally on reflexive Banach
spaces, the problem remained open for a long time;
Lomonosov~\cite{Lomonosov1991} conjectured that every adjoint operator
on a Banach space has a non-trivial closed invariant subspace (see
also~\cite[Conjecture~2]{AAST}). The recent proof of the existence of
an operator without non-trivial closed invariant subspaces on a complex
Hilbert space is due to Generative AI~\cite{CL}. The preprint~\cite{CL},
by Claude (Anthropic), is accompanied by a Lean formalisation of the
existence statement. An
exposition of this construction, together with a modification which
makes the operator quasinilpotent, is given in~\cite{Exp}. On a real
space, the existence of an operator without non-trivial closed
invariant subspaces follows from the complex case: if $D$ is such an
operator on a complex space and $a>\norm D$, then the real-linear
operator underlying $D+iaI$ has no non-trivial closed invariant
subspace (Lemma~\ref{lem:nonreal-translate}).

This paper has two aims. The first is to show that quasinilpotent,
quasidiagonal operators without non-trivial closed invariant subspaces
are abundant on complex and on real Hilbert spaces: they occur
arbitrarily close to every infinite amplification of a nilpotent
matrix, and on a real space they can be chosen such that their
complexifications have no non-trivial closed invariant subspaces either
(Theorem~\ref{thm:A}). The proof is a modification of the construction
of~\cite{CL}. It does not rely on the preprints~\cite{Exp,CL}: all the
statements from there which we use are proved again in
Section~\ref{sec:background}, so that the paper is self-contained. The
second aim is to compare the invariant subspaces of
an operator on a real space with those of its complexification. A
variant of the construction yields a quasinilpotent operator on a real
Hilbert space which has no non-trivial closed invariant subspace, while
its complexification has exactly four closed invariant subspaces
(Theorem~\ref{thm:C}). Thus a conjecture of Abramovich, Aliprantis,
Sirotkin and Troitsky~\cite[Conjecture~3]{AAST} fails, also for
quasinilpotent operators on Hilbert space. The conjecture and the
reasons for its failure are discussed in
Section~\ref{sec:intro-real}.

\subsection{Notation}

Throughout, $H$ is a separable infinite-dimensional Hilbert space over
$\FF=\RR$ or $\CC$. Inner products are linear in the first variable.
We write $\BB(H)$ and $\KK(H)$ for the bounded and the compact
operators on $H$, and $I$ for the identity operator. Unless the
contrary is stated, operators are bounded and linear, and subspaces are
closed. A subspace of $H$ is
\emph{non-trivial} if it is different from $\{0\}$ and $H$, and
$\Lat(T)$ is the lattice of invariant subspaces of an operator $T$.
The spectrum of an operator $D$ on a complex space is $\sigma(D)$, and
$\Cp=\{z\in\CC:\im z>0\}$ is the open upper half-plane. By a
\emph{matrix} over $\FF$ we mean an operator $N$ on a
finite-dimensional Hilbert space $K$ over $\FF$; the dimension of $K$
is the \emph{size} of $N$, and the \emph{infinite amplification} of
$N$ is the operator $N\otimes I$ on
$K\otimes\ell^2(\NN,\FF)$, the orthogonal sum of countably many copies
of $K$, which acts as $N$ on each copy.

\emph{Complexification.} For a real space $H$ let $H_\CC=H\oplus iH$,
with $\norm{x+iy}^2=\norm x^2+\norm y^2$, let $\gamma(x+iy)=x-iy$ be
its conjugation, and for $T\in\BB(H)$ let $T_\CC(x+iy)=Tx+iTy$. The map
$T\mapsto T_\CC$ is a unital, isometric, real-linear $*$-homomorphism
of $\BB(H)$ onto the set of operators on $H_\CC$ which commute with
$\gamma$. If $M$ is a subspace of $H$, then $M_\CC=M+iM$ is a subspace
of $H_\CC$, and the subspaces of this form are the subspaces of $H_\CC$
which are invariant under $\gamma$. If $M$ is invariant under $T$, then
$M_\CC$ is invariant under $T_\CC$. On a complex space we put
$H_\CC=H$ and $T_\CC=T$. We use the same notation for a real Banach
space $Y$, with the norm
$\norm{x+iy}=\sup_{\theta}\norm{x\cos\theta+y\sin\theta}$ on $Y_\CC$,
as in~\cite{AAST}. For this norm we also have $\norm{T_\CC}=\norm T$,
because
$\norm{T_\CC(x+iy)}=\sup_\theta\norm{T(x\cos\theta+y\sin\theta)}$, and
on a Hilbert space the two norms are equivalent.

\emph{Restriction of scalars.} For a complex Hilbert or Banach space
$X$ we write $X_\rl$ for $X$ regarded as a real space. If $X$ is a
Hilbert space, then $X_\rl$ is a real Hilbert space with the inner
product $\re\ip xy$. An operator $D$ on $X$, regarded as an operator on
$X_\rl$, is denoted by $D_\rl$. The subspaces of $X_\rl$ are the closed
real-linear subspaces of $X$.

\emph{Classes of operators.} An operator $T$ on $H$ is
\emph{quasinilpotent} if its spectral radius
$r(T)=\lim_n\norm{T^n}^{1/n}$ is zero; note that $r(T)=r(T_\CC)$. Let
$\QNil(H)$ be the set of quasinilpotent operators on $H$. We write
\[
 \Ltriv(H)=\{T\in\BB(H):\Lat(T)=\{0,H\}\},\qquad
 \Qtriv(H)=\{T\in\QNil(H):\Lat(T_\CC)=\{0,H_\CC\}\}.
\]
Thus $\Qtriv(H)\subset\QNil(H)\cap\Ltriv(H)$, with equality if
$\FF=\CC$. We put $\norm T_{\ess}=\inf_{K\in\KK(H)}\norm{T-K}$, and
call $T$ \emph{quasidiagonal} if there are finite-rank orthogonal
projections $P_n\to I$ strongly with $\norm{P_nT-TP_n}\to0$. A
\emph{unitary} is a linear isometry of a Hilbert space over $\FF$ onto
another one; for $\FF=\RR$ the unitaries are the orthogonal operators.
Two operators $A$ and $B$, on Hilbert spaces $H_A$ and $H_B$ over
$\FF$, are \emph{similar} if $A=WBW^{-1}$ for a bounded linear
bijection $W:H_B\to H_A$, and \emph{unitarily equivalent} over $\FF$ if
$W$ can be chosen unitary. We write $A\sim_aB$ if $A$ is a norm limit
of operators $W_nBW_n^{-1}$ with unitaries $W_n:H_B\to H_A$. This
relation, \emph{approximate unitary equivalence} over $\FF$, is
symmetric, because $\norm{W_n^{-1}AW_n-B}=\norm{A-W_nBW_n^{-1}}$, and
transitive. Finally
$C^*_\FF(I,T)$ is the norm-closed $*$-algebra over $\FF$ generated by
$I$ and $T$.

\subsection{Examples near an amplified nilpotent matrix}

Our first result shows that quasinilpotent operators without
non-trivial closed invariant subspaces exist near the infinite
amplification $N\otimes I$ of a prescribed nilpotent matrix $N$, and
that they can be chosen with several additional properties.

\begin{maintheorem}[Approximation near an amplified nilpotent matrix]\label{thm:A}
Let $N$ be a nilpotent operator on a non-zero finite-dimensional
Hilbert space $K$ over $\FF$, let $\delta>0$, and let $(a_k)_{k\ge1}$
be a sequence of positive numbers. On $H=K\otimes\ell^2(\NN,\FF)$ there
are an operator $T\in\Qtriv(H)$ and a strictly increasing sequence of
integers $d_0=\dim K<d_1<d_2<\cdots$ with the following properties.
\begin{enumerate}[label=\textup{(\alph*)}]
\item $\norm{T-N\otimes I}<\delta$, and $\norm T=\norm N$ if $N\ne0$.
\item $T$ is the norm limit of a sequence of operators $B_n$,
$n\ge0$, where $B_n$ is unitarily equivalent over $\FF$ to
$M_n\otimes I$ for a nilpotent matrix $M_n$ over $\FF$ of size $d_n$
which is cyclic, that is, similar to a single Jordan cell. In
particular $T$ and $T_\CC$ are quasidiagonal.
\item $\norm X_{\ess}=\norm X$ for every $X\in C^*_\FF(I,T)$, and
$\norm{T_\CC}_{\ess}=\norm T$. Hence $C^*_\FF(I,T)$ contains no
non-zero compact operator. Moreover $T\sim_aT\otimes I_{\ell^2}$, and
in particular $T\sim_aT\oplus T$.
\item $\norm{T^{d_n}}\le a_{d_n}$ for every $n\ge0$.
\end{enumerate}
\end{maintheorem}

By part~\textup{(d)}, the powers of $T$ can be made to decay along a
subsequence as fast as one wishes. Every separable
infinite-dimensional Hilbert space over $\FF$ is isometrically
isomorphic to $K\otimes\ell^2(\NN,\FF)$, so $\Qtriv(H)$ is non-empty
over both fields. The case $K=\FF$, $N=0$ of
the theorem contains the following statement.

\begin{corollary}[A quasinilpotent and quasidiagonal example]\label{thm:B}
Let $\FF=\RR$ or $\CC$. On every separable infinite-dimensional Hilbert
space $H$ over $\FF$ there is a quasinilpotent, quasidiagonal operator
$T$ such that the only closed invariant subspaces of $T_\CC$ are
$\{0\}$ and $H_\CC$. In particular the only closed invariant subspaces
of $T$ are $\{0\}$ and $H$.
\end{corollary}

For $\FF=\CC$, a quasinilpotent operator without non-trivial closed
invariant subspaces was obtained in~\cite{Exp}, by a modification of
the construction of~\cite{CL}. Theorem~\ref{thm:A} adds the
approximation near a prescribed amplification and the properties
\textup{(b)}--\textup{(d)}, over both fields, and, over $\RR$,
quasinilpotence together with the absence of invariant subspaces of the
complexification. Its proof, in Sections~\ref{sec:background}
and~\ref{sec:real-transfer}, follows the coupled-block construction
of~\cite{CL,Exp}; as said above, every statement taken from there is
proved again, and the perturbation step is new.

Every operator on a reflexive Banach space, in particular on a Hilbert
space, is an adjoint operator. Hence Theorem~\ref{thm:B} shows that the
conjecture of Lomonosov mentioned above fails over both fields, also
for quasinilpotent operators; for complex scalars this follows already
from~\cite{CL}.

By part~\textup{(b)} of Theorem~\ref{thm:A}, the operator $T$ is a norm
limit of operators which are similar to infinite amplifications of
single nilpotent Jordan cells, whose sizes tend to infinity. By a
result of
Lauric~\cite[Corollary~2.8]{Lauric97}, every norm limit of nilpotent
operators on a complex space which is not nilpotent is a norm limit of
operators of this form, and Lauric asked whether a norm limit of such
operators must have a non-trivial invariant
subspace~\cite[Problem~1$'$]{Lauric97}. By Theorem~\ref{thm:A} the
answer is negative.

\subsection{Real operators and their complexifications}\label{sec:intro-real}

For an operator $T$ on a real space $H$ there are two conditions to
distinguish: that $T$ has no non-trivial invariant subspace, that is,
$T\in\Ltriv(H)$, and that $T_\CC$ has none. The second condition
implies the first, because $M_\CC$ is a non-trivial invariant subspace
of $T_\CC$ whenever $M$ is a non-trivial invariant subspace of $T$.
Abramovich, Aliprantis, Sirotkin and Troitsky conjectured that the two
conditions are equivalent.

\begin{conjecture*}[{\cite[Conjecture~3]{AAST}}]
Let $T$ be an operator without non-trivial closed invariant subspaces
on a separable infinite-dimensional real Banach space. Then the
complexification $T_\CC$ has no non-trivial closed invariant subspace.
\end{conjecture*}

The real operators of Theorem~\ref{thm:A} satisfy both conditions.
Nevertheless the conjecture is false. To see why, let $T$ be as in the
conjecture, on a real Banach space $Y$.
By~\cite[Section~3 and Theorem~12]{AAST}, the non-trivial closed
invariant subspaces of $T_\CC$ are exactly the graphs
\[
 \{x+iSx:x\in\Omega\}
\]
of the closed operators $S$, defined on a dense linear manifold
$\Omega\subset Y$ which is invariant under $T$, such that
$S\Omega=\Omega$, $S^2=-I$ and $ST=TS$ on $\Omega$. In particular, the
conjecture fails for $T$ as soon as $T$ commutes with a \emph{bounded}
operator $S$ on $Y$ with $S^2=-I$. Such an operator is a complex
structure on $Y$: with $ix=Sx$ and a suitable equivalent norm, $Y$
becomes a complex Banach space $X$ with $X_\rl=Y$, and the operators
on $Y$ which commute with $S$ are the operators $D_\rl$ with
$D\in\BB(X)$~\cite[Lemmas~7 and~10]{AAST}. Hence $D_\rl$ is a
counterexample to the conjecture for every operator $D$ on a separable
infinite-dimensional complex Banach space $X$ such that
\begin{equation}\label{eq:real-transitive}
 \text{the only closed real-linear subspaces of $X$ which are
 invariant under $D$ are $\{0\}$ and $X$.}
\end{equation}
Condition \eqref{eq:real-transitive} is stronger than the absence of
non-trivial closed complex invariant subspaces; for instance, it fails
if $D$ is the complexification of an operator on a real space.
However, if the spectrum of $D$ lies in the open upper half-plane,
then the multiplication by $i$ is a norm limit of polynomials in $D$
with real coefficients, so every closed real-linear subspace invariant
under $D$ is a complex subspace (Lemma~\ref{lem:nonreal-translate}).
Since adding a multiple of $iI$ moves the spectrum into the upper
half-plane without changing the invariant subspaces, we obtain the
following statement, which is proved in
Section~\ref{sec:realification}.

\begin{proposition}\label{prop:banach}
Let $D$ be an operator without non-trivial closed invariant subspaces
on a non-zero complex Banach space $X$, and let $a$ be a real number larger than
the spectral radius of $D$. Let $T=(D+iaI)_\rl$ and let $J=(iI)_\rl$ be
the multiplication by $i$, both regarded as operators on the real
Banach space $X_\rl$. Then $J^2=-I$, $TJ=JT$, the operator $T$ has no
non-trivial closed invariant subspace, and $T_\CC$ has exactly four
closed invariant subspaces: $\{0\}$, $(X_\rl)_\CC$, and the graphs
$\{x\mp iJx:x\in X_\rl\}$ of $\mp J$.
\end{proposition}

Applied to Read's operator on the complex space
$\ell^1$~\cite{Read85} and to an operator without non-trivial closed
invariant subspaces on a complex Hilbert space (Theorem~\ref{thm:B},
or~\cite{CL}), the proposition shows that the conjecture fails on a
separable real Banach space and on a real Hilbert space. The argument uses only the
existence of an operator without non-trivial closed invariant
subspaces on a complex Banach space. It also shows that Corollary~11
of~\cite{AAST}, according to which an operator without non-trivial
closed invariant subspaces on an infinite-dimensional real Banach
space commutes with no bounded operator $S$ with $S^2=-I$, is not
correct as stated.

In Proposition~\ref{prop:banach} the conjecture fails for a spectral
reason: the spectrum of $T_\CC$ consists of $\sigma(D)+ia$ and of its
mirror image in the real axis, and the two non-trivial invariant
subspaces of $T_\CC$ are the corresponding spectral subspaces. This
leaves open whether the conjecture holds for operators whose
complexification has connected spectrum, for instance for
quasinilpotent operators. For these the argument above is not
available: if the spectrum of $D$ contains a real number $s$, then
$iI$ is not a norm limit of operators $q(D)$, with $q$ a polynomial
with real coefficients, because the spectrum of $q(D)-iI$ contains
$q(s)-i$, a number of modulus at least one. The next theorem shows
that the conjecture fails for quasinilpotent operators as well.

\begin{maintheorem}[A real quasinilpotent operator and its complexification]\label{thm:C}
On every separable infinite-dimensional real Hilbert space $H$ there
are a quasinilpotent, quasidiagonal operator $A\in\Ltriv(H)$ and an
orthogonal operator $J$ on $H$ with $J^2=-I$ and $AJ=JA$ such that
$A_\CC$ has exactly four invariant subspaces: $\{0\}$, $H_\CC$, and
the two eigenspaces
\[
 H^\pm=\ker(J_\CC\mp iI)=\{x\mp iJx:x\in H\}
\]
of $J_\CC$, which are the graphs of $\mp J$. In particular
\[
 A\in\bigl(\QNil(H)\cap\Ltriv(H)\bigr)\setminus\Qtriv(H).
\]
\end{maintheorem}

The operator $A$ is of the form $T_\rl$, where $T$ is a quasinilpotent
operator without non-trivial invariant subspaces on a complex Hilbert
space, and $J$ is the multiplication by $i$. The operator $T$ is
obtained by the construction which proves Theorem~\ref{thm:A}, with a
non-real phase in one of its steps. The phase is chosen such that
$iT^2$, instead of $iI$, is a limit of polynomials in $T$ with real
coefficients, now in the strong operator topology. This weaker
property still implies \eqref{eq:real-transitive}, and it determines
the invariant subspaces of $A_\CC$. The two non-trivial ones are
graphs of bounded operators, as in~\cite[Theorem~12(2)]{AAST}, and
they are minimal. The operator $A$ shares further properties with the
operators of Theorem~\ref{thm:A} (Remark~\ref{rem:more}).

The real operators of Theorem~\ref{thm:A} cannot be obtained in this
way from complex examples: the complexification of an operator of the
form $D_\rl$ always has non-trivial invariant subspaces
(Lemma~\ref{lem:graphs}). Nor can the construction of~\cite{Exp,CL} be
repeated verbatim with real matrices, since one of its steps uses
non-real scalars. We replace this step by one in which conjugate pairs
of scalars are realised by $2\times2$ real companion matrices
(Proposition~\ref{prop:real-step}). The resulting operators are real,
but the vectors against which they are tested are complex at every
stage. The construction can also be carried out inside a UHF
$C^*$-algebra (Proposition~\ref{prop:UHF}).

\subsection{Organisation}

Sections~\ref{sec:background} and~\ref{sec:real-transfer} prove
Theorem~\ref{thm:A}. Section~\ref{sec:background} presents the
coupled-block construction: towers of blocks, the limit operator, and
the criterion under which the limit operator has no non-trivial
invariant subspace. We state all definitions and prove every assertion
that we use. The new ingredients are in
Section~\ref{sec:real-transfer}: the perturbation step with real
companion matrices, the bookkeeping which shows that real subspaces,
norms, essential norms and the generated $C^*$-algebras are
controlled, and the construction in a UHF algebra.
Section~\ref{sec:real-complex} is devoted to the invariant subspaces
of complexifications. It contains the proofs of
Proposition~\ref{prop:banach} and of Theorem~\ref{thm:C}, and some
remarks, in particular on the questions of~\cite{AAST}.

\section{The coupled-block construction}\label{sec:background}

This section presents the part of the construction
of~\cite{Exp,CL} that we need, with proofs. The spaces in this section
are complex. The only new points are the treatment of real blocks and
Lemma~\ref{lem:Wn}.

\subsection{Blocks}

A \emph{block} $(K,t)$ is a complex Hilbert space $K$ of finite
dimension $d\ge1$ together with a cyclic nilpotent operator $t$ on $K$.
If $e$ is a cyclic vector, then $e,te,\ldots,t^{d-1}e$ is a basis of
$K$ and $t^d=0$: the vectors $t^je$ up to the first vanishing one are
linearly independent, as one sees by applying powers of $t$ to a linear
relation, and they span $K$ by cyclicity. Consequently
\begin{equation}\label{eq:chain-a}
 \ran t^k=\ker t^{d-k}\qquad(0\le k\le d),
\end{equation}
both sides being spanned by $t^ke,\ldots,t^{d-1}e$. Every non-zero
$v\in K$ has an \emph{order} $k$, defined by
$v\in\ran t^k\setminus\ran t^{k+1}$. Writing $v=t^kg(t)e$ with a
polynomial $g$, we have $g(0)\ne0$, so $g(t)$ is invertible and its
inverse is a polynomial in $t$. Hence, for all $j\ge0$,
\begin{equation}\label{eq:chain-b}
 \{t^jp(t)v:p\in\CC[z]\}=\ran t^{k+j}.
\end{equation}
Let $\II(t)=\{t^2p(t):p\in\CC[z]\}$ and let $\II_1(t)$ be its closed
unit ball in the operator norm. Every $A\in\II(t)$ is of the form
$A=q_A(t)$ for a unique polynomial
$q_A(z)=\sum_{j=2}^{d-1}a_jz^j$ (zero if $d\le2$). We put
\begin{equation}\label{eq:L}
 L(t)=\max\Bigl\{1,\ \sup_{A\in\II_1(t)}\sum_{j=2}^{d-1}j\lvert a_j\rvert\Bigr\},
\end{equation}
which is finite because $\II(t)$ is finite-dimensional. A block is
\emph{real} if $K$ is the complexification $(K_\RR)_\CC$ of a real
Hilbert space $K_\RR$, which we call the \emph{real subspace} of $K$,
and $t$ maps $K_\RR$ into itself. A real block has a
cyclic vector in $K_\RR$, since $t^{d-1}\ne0$ cannot vanish on $K_\RR$.

\subsection{Slots}

For an integer $D\ge3$ let $K^D=K\otimes\CC^D$ be the orthogonal sum of
$D$ copies of $K$, called \emph{slots} and numbered $0,\ldots,D-1$. For
$v\in K^D$ we write $v_j$ for its component in slot $j$, and for
$b\in K$ we write $[b]_j$ for the vector with $b$ in slot $j$ and zero
elsewhere. For $A\in\BB(K)$ the operator $A\otimes I_D$ acts as $A$ in
every slot. Let $\iota_-b=[b]_0$ and $\iota_+b=[b]_{D-1}$ be the
inclusions of the two end slots, and put
\[
 E_\pm=\iota_\pm\iota_\pm^*,\qquad V_\pm=\sqrt2\,\iota_\pm^*,\qquad
 \iota=(\iota_-+\iota_+)/\sqrt2 .
\]
Thus $E_\pm$ are the projections onto the end slots, $\iota:K\to K^D$
is an isometry, and $V_\pm\iota=I_K$. Given $A_-,A_+\in\BB(K)$, we
write $A_-\oplus0\oplus\cdots\oplus0\oplus A_+$ for the operator
$\iota_-A_-\iota_-^*+\iota_+A_+\iota_+^*$, which acts as $A_-$ in
slot $0$, as $A_+$ in slot $D-1$, and as zero in the other slots. If $K$ has the real
subspace $K_\RR$, the real subspace of $K^D$ is $K_\RR^D$.

\subsection{Towers}

\begin{definition}[{\cite[Definition~6.1]{Exp}}]\label{def:tower}
A \emph{tower} consists of blocks $(K_n,t_n)$, $n\ge0$, with
$\norm{t_n}\le1$, of integers $D_n\ge3$ with $K_n=K_{n-1}^{D_n}$ for
$n\ge1$, and of numbers $\tau_n,\mu_n,\Gamma_n>0$, $n\ge1$, such that
the following holds for every $n\ge1$. The maps $\iota_n$, $V_n^\pm$
are those of the step from $K_{n-1}$ to $K_n$.
\begin{enumerate}[label=\textup{(T\arabic*)},leftmargin=3.2em]
\item $\norm{t_n-t_{n-1}\otimes I_{D_n}}\le\tau_n$ and
$\tau_{n+1}\le\tau_n/2$.
\item If $v,w\in K_n$ satisfy $\norm v,\norm w\le2$ and
$\norm{V_n^-v},\norm{V_n^+w}\ge1/2$, then there is $A\in\II_1(t_n)$
with $\re\ip{Av}{w}\ge\mu_n$.
\item For all $A_-,A_+\in\II_1(t_{n-1})$ there is $A\in\II_1(t_n)$ with
$\norm{A-(A_-\oplus0\oplus\cdots\oplus0\oplus A_+)}\le\Gamma_n$.
\item $2L(t_n)\tau_{n+1}\le\Gamma_{n+1}$ and
$\sum_{k>n}\Gamma_k\le\mu_n/4$.
\end{enumerate}
The tower is \emph{fast} if, with $d_n=\dim K_n$,
\begin{enumerate}[label=\textup{(T\arabic*)},leftmargin=3.2em,start=5]
\item $2d_n\tau_{n+1}\le2^{-nd_n}$ for every $n\ge0$.
\end{enumerate}
The tower is \emph{real} if all its blocks are real and
$K_{n,\RR}=K_{n-1,\RR}^{D_n}$ for $n\ge1$. The vectors and operators in
\textup{(T2)} and \textup{(T3)} are complex also in a real tower.
\end{definition}

Condition \textup{(T2)} says that the algebra generated by $t_n$
couples the first slot to the last, and \textup{(T3)} that operators
acting independently in the two end slots can almost be realised in
this algebra. The existence of towers is the subject of
Section~\ref{sec:real-transfer}.

\emph{The limit space.} Identify $K_{n-1}$ with its image under the
isometry $\iota_n$, let $H$ be the completion of $\bigcup_nK_n$, and
let $P_n$ be the orthogonal projection of $H$ onto $K_n$. The $P_n$
have finite rank and increase strongly to $I$. In a real tower,
$\iota_n$ maps $K_{n-1,\RR}$ into $K_{n,\RR}$, and we let $H_\RR$ be
the closure of $\bigcup_nK_{n,\RR}$. The conjugations of the $K_n$ are
compatible with the inclusions and extend to a conjugation of $H$ whose
fixed space is $H_\RR$. Thus $H=(H_\RR)_\CC$, and every $P_n$
maps $H_\RR$ into itself; we call $H_\RR$ the real subspace of the
limit space.

\emph{Amplification.} Let $A\in\BB(K_n)$. For $m\ge n$ the operator
$A\otimes I_{D_{n+1}}\otimes\cdots\otimes I_{D_m}$ on $K_m$ has norm
$\norm A$ and, since
$(B\otimes I_{D_{m+1}})\iota_{m+1}=\iota_{m+1}B$ for every $B\in\BB(K_m)$, these
operators are compatible with the inclusions. They define a bounded
operator $\widehat A$ on $H$ with the following properties.
\begin{enumerate}[label=\textup{(A\arabic*)},leftmargin=3.2em]
\item $A\mapsto\widehat A$ is a unital isometric $*$-homomorphism of
$\BB(K_n)$ into $\BB(H)$.
\item $K_m$ reduces $\widehat A$ for every $m\ge n$, and
$\widehat A|_{K_n}=A$.
\item $\widehat{A\otimes I_{D_{n+1}}}=\widehat A$.
\item In a real tower, $\widehat A$ maps $H_\RR$ into itself if $A$
maps $K_{n,\RR}$ into itself.
\end{enumerate}
For \textup{(A2)}, note that $K_m$ is invariant under both $\widehat A$
and $\widehat{A^*}=(\widehat A)^*$.

\begin{lemma}\label{lem:Wn}
For every $n\ge0$ there is a unitary
$W_n:K_n\otimes\ell^2(\NN,\CC)\to H$ such that
\[
 W_n(A\otimes I)W_n^*=\widehat A\qquad(A\in\BB(K_n)).
\]
In a real tower, $W_n$ can be chosen to map
$K_{n,\RR}\otimes\ell^2(\NN,\RR)$ onto $H_\RR$.
\end{lemma}
\begin{proof}
For $m\ge n$ we have $K_m=K_n\otimes L_m$ with
$L_m=\bigotimes_{j=n+1}^m\CC^{D_j}$ and $L_n=\CC$, and the inclusion
of $K_m$ in $K_{m+1}$ is $u\mapsto u\otimes h_{m+1}$, where
$h_j=(1,0,\ldots,0,1)/\sqrt2\in\RR^{D_j}$. For each $j>n$ choose a real
orthonormal basis $(f^{(j)}_a)_{0\le a<D_j}$ of $\RR^{D_j}$ with
$f^{(j)}_0=h_j$. For a sequence $a=(a_j)_{j>n}$ with $0\le a_j<D_j$ and
$a_j=0$ for $j>m$, the vector
$f_a=f^{(n+1)}_{a_{n+1}}\otimes\cdots\otimes f^{(m)}_{a_m}\in L_m$
(for $m=n$ this is the number $1\in L_n=\CC$) is identified by the
inclusions with
$f_a\otimes h_{m+1}\otimes\cdots\otimes h_{m'}\in L_{m'}$ for every
$m'>m$, so it depends only on $a$. The vectors $f_a$, for $a$ ranging
over the countably infinite set of sequences that are eventually zero,
are orthonormal, as one sees at a common level, and those with $a_j=0$
for $j>m$ form a basis of $L_m$. Enumerate these sequences as
$a(1),a(2),\ldots$ and define $W_n(u\otimes\delta_k)=u\otimes f_{a(k)}$
for $u\in K_n$, where $(\delta_k)$ is the standard basis of $\ell^2$.
Then $W_n$ is isometric and its range contains every $K_m$, so it is
unitary. On $K_m=K_n\otimes L_m$ the operator $\widehat A$ acts as
$A\otimes I_{L_m}$, which gives $\widehat AW_n=W_n(A\otimes I)$ on a
dense set. In a real tower the vectors $f_a$ are real, and those with
$a_j=0$ for $j>m$ span $L_{m,\RR}$ over $\RR$, which gives the last
assertion.
\end{proof}

\emph{The limit operator.} By \textup{(T1)}, \textup{(A1)} and
\textup{(A3)},
$\norm{\widehat t_{n+1}-\widehat t_n}
 =\norm{t_{n+1}-t_n\otimes I_{D_{n+1}}}\le\tau_{n+1}$. Hence the
contractions $\widehat t_n$ converge in norm to a contraction $T$ on
$H$, the \emph{limit operator} of the tower, and
\begin{equation}\label{eq:ref-tail}
 \norm{T-\widehat t_n}\le\sum_{j>n}\tau_j\le2\tau_{n+1},
 \qquad \widehat t_n^{\,d_n}=0 .
\end{equation}
For contractions $a,b$ and $j\ge1$ one has
$\norm{a^j-b^j}\le j\norm{a-b}$, by writing the difference as a
telescoping sum. Hence, if $N\ge1$ and $A\in\II_1(t_N)$, then
\eqref{eq:L}, \eqref{eq:ref-tail} and \textup{(T4)} give
\begin{equation}\label{eq:ref-transfer}
 \norm{q_A(T)-\widehat A}
 \le\sum_{j\ge2}j\lvert a_j\rvert\,\norm{T-\widehat t_N}
 \le2L(t_N)\tau_{N+1}\le\Gamma_{N+1}.
\end{equation}

\subsection{The tower criterion}

\begin{lemma}[Tower criterion {\cite[Theorems~7.3 and~8.3]{Exp}}]\label{thm:tower}
Let $T$ be the limit operator of a tower.
\begin{enumerate}[label=\textup{(\alph*)}]
\item For all unit vectors $\xi,\zeta\in H$ there is a polynomial
$q\in z^2\CC[z]$ with $\re\ip{q(T)\xi}{\zeta}>0$. In particular
$\Lat(T)=\{0,H\}$.
\item If the tower is fast, then $\norm{T^{d_n}}\le2^{-nd_n}$ for every
$n\ge0$, and $T$ is quasinilpotent.
\end{enumerate}
\end{lemma}
\begin{proof}
\textup{(a)} Fix $n\ge1$ such that $a=P_{n-1}\xi$ and $b=P_{n-1}\zeta$
satisfy $\norm{\xi-a},\norm{\zeta-b}\le1/8$; then
$7/8\le\norm a,\norm b\le1$. Let $N\ge n$ and put $v=P_N\xi$,
$w=P_N\zeta$. Since $a,b\in K_N$, we have
$\norm{v-a},\norm{w-b}\le1/8$.

\emph{Step 1: coordinates.} A \emph{choice} is a sequence
$s=(s_{n+1},\ldots,s_N)$ of signs. Let
$\iota^s=\iota_N^{s_N}\cdots\iota_{n+1}^{s_{n+1}}:K_n\to K_N$ be the
inclusion of $K_n$ as the copy in $K_N$ obtained by taking the first
or the last slot at each step according to $s$, and put
$V^s=2^{(N-n)/2}(\iota^s)^*$. For $N=n$ there is one choice, the empty
one, and $\iota^s=V^s=I$. The $\iota^s$ are isometries with mutually
orthogonal ranges, and the tower inclusion of $K_n$ in $K_N$ is
$2^{-(N-n)/2}\sum_s\iota^s$. Therefore
\begin{equation}\label{eq:average}
 V^su=u\quad(u\in K_n),\qquad
 2^{-(N-n)}\sum_s\norm{V^sy}^2\le\norm y^2\quad(y\in K_N).
\end{equation}

\emph{Step 2: good choices.} By \eqref{eq:average} applied to $y=v-a$,
the average of $\norm{V^sv-a}^2$ over all choices is at most $1/64$, so
at most a quarter of the choices satisfy $\norm{V^sv-a}\ge1/4$. The
same holds for $w$ and $b$. Call $s$ \emph{good} if
$\norm{V^sv-a}<1/4$ and $\norm{V^sw-b}<1/4$; at least half of the
choices are good. For a good choice,
$\norm{V^sv},\norm{V^sw}\le5/4$. Moreover $a$ belongs to $K_{n-1}$,
which is identified with $\iota_nK_{n-1}\subset K_n$, and
$V_n^-\iota_n=I$; thus $V_n^-a=a$. Since $\norm{V_n^-}=\sqrt2$,
\[
 \norm{V_n^-V^sv}\ge\norm a-\sqrt2/4\ge7/8-\sqrt2/4>1/2,
\]
and in the same way $\norm{V_n^+V^sw}>1/2$. By \textup{(T2)} there is
$A_s\in\II_1(t_n)$ with $\re\ip{A_sV^sv}{V^sw}\ge\mu_n$. For the other
choices put $A_s=0$. The operator $C=\sum_s\iota^sA_s(\iota^s)^*$ on
$K_N$ acts as $A_s$ in the copy of $K_n$ labelled by $s$ and as zero
on the orthogonal complement of these copies, and
\begin{equation}\label{eq:C}
 \re\ip{Cv}{w}=2^{-(N-n)}\sum_s\re\ip{A_sV^sv}{V^sw}\ge\mu_n/2 .
\end{equation}

\emph{Step 3: merging.} We claim that there is $A\in\II_1(t_N)$ with
\begin{equation}\label{eq:merge}
 \norm{A-C}\le\sum_{n<k\le N}\Gamma_k .
\end{equation}
More generally, for $n\le m\le N$ and a sequence
$s'=(s_{m+1},\ldots,s_N)$ of signs, let $C_{s'}$ be the operator on
$K_m$ defined like $C$, with the sum extended over the choices
$s=(s'',s')$ ending with $s'$ and with the inclusions of $K_n$ in
$K_m$ given by $s''$. We show by induction on $m$ that there is
$B_{s'}\in\II_1(t_m)$ with
$\norm{B_{s'}-C_{s'}}\le\sum_{n<k\le m}\Gamma_k$. For $m=n$ take
$B_{s'}=A_{s'}=C_{s'}$. For the step from $m$ to $m+1$, let
$s'=(s_{m+2},\ldots,s_N)$ and consider the two operators
\[
 C_{s'}=C_{(-,s')}\oplus0\oplus\cdots\oplus0\oplus C_{(+,s')},\qquad
 \widetilde B_{s'}=B_{(-,s')}\oplus0\oplus\cdots\oplus0\oplus B_{(+,s')}
\]
on $K_{m+1}$. The difference $\widetilde B_{s'}-C_{s'}$ acts as
$B_{(-,s')}-C_{(-,s')}$ in slot $0$, as $B_{(+,s')}-C_{(+,s')}$ in the
last slot and as zero in the other slots, so its norm is the larger of
the norms of these two operators, which is at most
$\sum_{n<k\le m}\Gamma_k$. By
\textup{(T3)} there is $B_{s'}\in\II_1(t_{m+1})$ with
$\norm{B_{s'}-\widetilde B_{s'}}\le\Gamma_{m+1}$. This proves the
induction step, and the case $m=N$ is \eqref{eq:merge}.

\emph{Step 4: transfer to $T$.} By \textup{(A2)}, $\widehat A$
commutes with $P_N$ and $\widehat A|_{K_N}=A$. Hence
\[
 \ip{\widehat A\xi}{\zeta}=\ip{Av}{w}
     +\ip{\widehat A(\xi-v)}{\zeta-w}.
\]
Since $\norm v,\norm w\le1$ and $\norm{\widehat A}\le1$, we deduce from
\eqref{eq:C}, \eqref{eq:merge}, \eqref{eq:ref-transfer} and
\textup{(T4)} that
\[
 \re\ip{q_A(T)\xi}{\zeta}
 \ge\frac{\mu_n}2-\sum_{n<k\le N+1}\Gamma_k-\norm{\xi-v}\,\norm{\zeta-w}
 \ge\frac{\mu_n}4-\norm{\xi-v}\,\norm{\zeta-w}.
\]
Here $n$ is fixed and the last term tends to zero as $N\to\infty$, so
the right-hand side is positive for large $N$. This proves the first
assertion with $q=q_A$. If $M$ were an invariant subspace of $T$
different from $0$ and $H$, unit vectors $\xi\in M$ and $\zeta\perp M$
would give $\ip{q(T)\xi}{\zeta}=0$ for every polynomial $q$.

\textup{(b)} By \eqref{eq:ref-tail} and \textup{(T5)},
$\norm{T^{d_n}}=\norm{T^{d_n}-\widehat t_n^{\,d_n}}
 \le d_n\norm{T-\widehat t_n}\le2d_n\tau_{n+1}\le2^{-nd_n}$. Hence
$r(T)\le2^{-n}$ for every $n$.
\end{proof}

Part~\textup{(b)} is an instance of an observation of Apostol and
Salinas~\cite[Proposition~4.1]{AS75}: an operator $T$ is quasinilpotent
as soon as there are nilpotent operators $Q_n$, with $Q_n^{o_n}=0$,
such that $\liminf_n\norm{T-Q_n}^{1/o_n}=0$. Condition \textup{(T5)} is
a quantitative form of this hypothesis for $Q_n=\widehat t_n$ and
$o_n=d_n$.

\subsection{Joining chains}

The next lemma produces a cyclic nilpotent operator from two commuting
ones. It will be applied with $x=t\otimes I_D$.

\begin{lemma}[Joining finite chains]\label{lem:joining}
Let $x,y$ be operators on a space with a basis
$(g_{ij})_{0\le i<d,\,0\le j<D}$ such that
\[
 xg_{ij}=g_{i+1,j},\qquad yg_{ij}=g_{i,j+1},\qquad
 \text{where}\quad g_{d,j}=g_{i,D}=0 .
\]
Define $R$ by $Rg_{d-1,j}=g_{0,j+1}$ and $Rg_{ij}=0$ for $i<d-1$. For
every non-zero scalar $c$ the operator $S=x+cR$ satisfies
\[
 S^{i+dj}g_{00}=c^jg_{ij},\qquad S^{dD}=0,\qquad
 S^d=c\,y .
\]
In particular $S$ is nilpotent with cyclic vector $g_{00}$.
\end{lemma}
\begin{proof}
List the basis as
$g_{00},\ldots,g_{d-1,0},g_{01},\ldots,g_{d-1,1},g_{02},\ldots$. The
operator $S$ sends each vector of the list to the next one, with
weight $1$ inside a column $j$ and weight $c$ from the end of
a column to the beginning of the next, and it annihilates the last
vector. This gives the first two identities. Applying $S$ exactly $d$
times moves $g_{ij}$ to the vector in the same position of the next
column and crosses the end of a column once, so
$S^dg_{ij}=c\,g_{i,j+1}=c\,yg_{ij}$.
\end{proof}

\section{A perturbation step with real matrices}\label{sec:real-transfer}

Given a block $(K,t)$, we construct a block $(K^D,S)$ with $S$ close to
$t\otimes I_D$ for which the conditions \textup{(T2)} and \textup{(T3)} of
Definition~\ref{def:tower} hold, and which is real if $(K,t)$ is. Iterating this step gives
towers.

\subsection{Cancellation with real quadratic factors}

The step is built from an operator $y$ on $K^D$ which commutes with
$x=t\otimes I_D$, whose diagonal entries in the two end slots are $-t$
and $t$, and which satisfies $y^D=0$.
In~\cite[Proposition~5.1]{Exp} the diagonal entry of $y$ in each slot
is a multiple $wt$ of $t$, with multipliers $w=-1,1$ in the end slots
and small multipliers $w$ in the interior slots, chosen such that
$(1-z^2)\prod_w(1-wz)\equiv1\pmod{z^d}$; this congruence gives
$y^D=0$. For $d\ge3$, comparing the coefficients of $z$ and $z^2$ shows
that the interior multipliers satisfy $\sum_ww^2=-2$, so they cannot
all be real, and $y$ does not map the real subspace $K_\RR^D$ into itself.
The remedy is to group the interior multipliers in conjugate pairs
$w,\bar w$ and to let each pair act on two slots by a real $2\times2$
matrix. The following lemma provides the pairs, in the form of the real
quadratic factors $(1-wz)(1-\bar wz)$.

\begin{lemma}[Real quadratic factors]\label{lem:real-cancellation}
For every integer $d\ge1$ and every $0<\tau\le1$ there exist an integer
$\nu\ge d$ and real numbers $\alpha_\ell,\beta_\ell$,
$1\le\ell\le\nu$, such that
\begin{equation}\label{eq:real-cancellation}
 \lvert\alpha_\ell\rvert\le\tau,\qquad 0\le\beta_\ell\le\tau^2/4,\qquad
 (1-z^2)\prod_{\ell=1}^{\nu}(1-\alpha_\ell z+\beta_\ell z^2)
             \equiv1\pmod{z^d}.
\end{equation}
If \eqref{eq:real-cancellation} has a solution with $\nu$ factors, it
has one with $\nu'$ factors for every $\nu'\ge\nu$.
\end{lemma}

\begin{proof}
A factor with $\alpha_\ell=\beta_\ell=0$ is equal to $1$, which gives
the last assertion. For $d\le2$ take $\nu=d$ and all factors equal to
$1$. Let $d\ge3$, put $h=\lfloor(d-1)/2\rfloor$ and $r=2/\tau$, and let
$m$ be an integer with $m\ge\sum_{j=1}^hr^{2j}$. Let
$P(u)=\sum_{j=0}^ha_ju^j$ be the Taylor polynomial of degree $h$ of
$(1-u)^{-1/m}$ at $0$. By the binomial series, $a_0=1$ and, for
$j\ge1$,
\[
 a_j=\frac1{mj}\prod_{k=1}^{j-1}\Bigl(1+\frac1{mk}\Bigr)
    \le\frac1{mj}\prod_{k=1}^{j-1}\Bigl(1+\frac1k\Bigr)=\frac1m .
\]
Hence
\[
 \sum_{j=1}^ha_jr^{2j}\le\frac1m\sum_{j=1}^hr^{2j}\le1,
 \qquad\text{and so}\qquad
 \lvert P(z^2)-1\rvert<1\quad(\lvert z\rvert<r).
\]
Thus all zeros of the real polynomial $P(z^2)$ have modulus at least
$r$, and none of them is real because the $a_j$ are positive. The
$2h$ zeros therefore form $h$ conjugate pairs. If $w,\bar w$ are the
reciprocals of the zeros of a pair, then $\lvert w\rvert\le\tau/2$, the
factor $(1-wz)(1-\bar wz)=1-2\re(w)z+\lvert w\rvert^2z^2$ satisfies the
bounds in \eqref{eq:real-cancellation}, and $P(z^2)$ is the product of
these $h$ factors since $P(0)=1$. Finally
$P(u)^m=(1-u)^{-1}+O(u^{h+1})$, so
\[
 (1-z^2)P(z^2)^m=1+O(z^{2h+2})\qquad(z\to0).
\]
As $2h+2\ge d$, this is the congruence in \eqref{eq:real-cancellation}
with $\nu=hm$ factors, and $hm\ge m\ge r^{2h}\ge4^h\ge2h+2\ge d$.
\end{proof}

\subsection{The companion step}

\begin{proposition}[Real companion step]\label{prop:real-step}
Let $(K,t)$ be a block of dimension $d$, let $L=L(t)$ be as in
\eqref{eq:L}, and let $0<\tau\le1-\norm t$. There are an even integer
$D\ge2d+2$, a block $(K^D,S)$ and a number $\mu>0$ with the following
properties.
\begin{enumerate}[label=\textup{(\alph*)}]
\item $\norm{S-t\otimes I_D}\le\tau$ and $\norm S\le1$.
\item If $v,w\in K^D$ satisfy $\norm v,\norm w\le2$ and
 $\norm{V_-v},\norm{V_+w}\ge1/2$, then there is $A\in\II_1(S)$ with
 $\re\ip{Av}{w}\ge\mu$.
\item For all $A_-,A_+\in\II_1(t)$ there is $G\in\II_1(S)$ with
 $\norm{G-(A_-\oplus0\oplus\cdots\oplus0\oplus A_+)}\le7L\tau$.
\item If $(K,t)$ is a real block, then so is $(K^D,S)$, with real subspace
 $K_\RR^D$.
\item For every complex number $\lambda$ of modulus one there are a
 block $(K^D,S_\lambda)$, with the same $D$, a number
 $\varepsilon>0$ and an operator $y$ on $K^D$ such that
 \textup{(a)}, \textup{(b)} and \textup{(c)} hold for $S_\lambda$, with
 a number $\mu$ which may depend on $\lambda$, and such that
 \[
  S_\lambda^{\,d}=\lambda\varepsilon\,y,\qquad \norm y\le1,\qquad
  \norm{y-(t\otimes I_D)(E_+-E_-)}\le2\tau .
 \]
\end{enumerate}
In \textup{(b)} and \textup{(c)} the vectors and the operators are
complex, also in the situation of \textup{(d)}. Moreover, $D$ can be
replaced by any larger even integer; in particular $D$ can be chosen to
be a power of $2$.
\end{proposition}

\begin{proof}
Choose $\nu$ and $\alpha_\ell,\beta_\ell$ as in
Lemma~\ref{lem:real-cancellation}; by that lemma, $\nu$ can be replaced
by any larger integer. Put
\[
 D=2\nu+2,\qquad \kappa=\tau/2,\qquad x=t\otimes I_D,\qquad
 Z=x(E_+-E_-).
\]
The slots $0$ and $D-1$ are the end slots, and the interior slots are
grouped in the pairs $(2\ell-1,2\ell)$, $1\le\ell\le\nu$. Define $y$
on $K^D$ by
\begin{equation}\label{eq:real-companion}
\begin{aligned}
 (yv)_0&=-tv_0,\\
 (yv)_{2\ell-1}&=\kappa v_{2\ell-2}
                   -(\beta_\ell/\kappa)\,t^2v_{2\ell},&
 (yv)_{2\ell}&=\kappa v_{2\ell-1}+\alpha_\ell\,tv_{2\ell}
                   &&(1\le\ell\le\nu),\\
 (yv)_{D-1}&=\kappa v_{D-2}+tv_{D-1}.
\end{aligned}
\end{equation}
Thus $y$ is the sum of three operators: the shift $\kappa$ from each
slot to the next; a diagonal part, equal to $-t$ and $t$ in the end
slots, to $\alpha_\ell t$ in slot $2\ell$ and to zero in slot
$2\ell-1$; and the backward entries $-(\beta_\ell/\kappa)t^2$ from slot
$2\ell$ to slot $2\ell-1$. The compression of $y$ to the pair of slots
$(2\ell-1,2\ell)$, whose lower left entry comes from the shift, is the
matrix
\begin{equation}\label{eq:Y}
 Y_\ell=\begin{pmatrix}
             0&-(\beta_\ell/\kappa)\,t^2\\
             \kappa I&\alpha_\ell\,t
         \end{pmatrix},\qquad
 Y_\ell^2-\alpha_\ell(t\oplus t)Y_\ell+\beta_\ell(t\oplus t)^2=0 ,
\end{equation}
as a direct multiplication shows. In other words, $Y_\ell$ is the
companion matrix of the polynomial
$z^2-\alpha_\ell tz+\beta_\ell t^2$ with coefficients in
the commutative algebra generated by $t$, conjugated by
$\operatorname{diag}(1,\kappa)$. The conjugation balances the two
off-diagonal entries: both have norm at most $\tau/2$.

All entries of $y$ are real polynomials in $t$. Hence $xy=yx$, and $y$
maps $K_\RR^D$ into itself if $t$ maps $K_\RR$ into itself. The shift
has norm $\kappa=\tau/2$. The backward entries vanish off mutually
orthogonal slots and have their ranges in mutually orthogonal slots, so
their sum has norm at most
$\max_\ell(\beta_\ell/\kappa)\norm{t^2}\le\tau/2$. The diagonal part
has norm at most $\norm t$, and its interior part has norm at most
$\tau$. Since $Z$ is the end part of the diagonal,
\begin{equation}\label{eq:real-norms}
 \norm y\le\norm t+\tau\le1,\qquad \norm{y-Z}\le2\tau .
\end{equation}

\emph{Nilpotence of $y$.} Consider the filtration of $K^D$ by the
subspaces $F_k$, $0\le k\le\nu+2$, where $F_k$ consists of the vectors
supported in the slots of index at least $2k-1$; thus $F_0=K^D$,
$F_{\nu+1}$ is the last slot and $F_{\nu+2}=0$. By
\eqref{eq:real-companion}, $x$ and $y$ map each $F_k$ into itself. On
$F_0/F_1$, which is slot $0$, $y$ acts as $-t$ and $x$ as $t$; on
$F_\ell/F_{\ell+1}$, $1\le\ell\le\nu$, which is the $\ell$th pair, $y$
acts as $Y_\ell$ and $x$ as $t\oplus t$; on $F_{\nu+1}$, $y$ and $x$
both act as $t$. By \eqref{eq:Y}, the operators
\[
 y+x,\qquad y^2-\alpha_\ell xy+\beta_\ell x^2\quad(1\le\ell\le\nu),
 \qquad y-x
\]
map $F_0$ into $F_1$, $F_\ell$ into $F_{\ell+1}$, and $F_{\nu+1}$ into
$0$, respectively. Their product is therefore zero. Since $x$ and $y$
commute, this product is $\sum_{k=0}^Df_kx^ky^{D-k}$, where
$\sum_kf_kz^k$ is the polynomial on the left of the congruence in
\eqref{eq:real-cancellation}. As $f_0=1$, $f_1=\cdots=f_{d-1}=0$ and
$x^d=0$, we obtain $y^D=0$.

\emph{The block $(K^D,S)$.} Choose a cyclic vector $e$ of $t$, in
$K_\RR$ if $(K,t)$ is real, and put $g_{ij}=x^iy^j[e]_0$ for
$0\le i<d$ and $0\le j<D$. Only the shift part of $y$ moves a vector to
a slot of higher index, and it moves it by one slot. Hence $g_{ij}$ is
supported in the slots $0,\ldots,j$ and its component in slot $j$ is
$\kappa^jt^ie$. In a linear relation among the $g_{ij}$, looking at the
last slot which occurs and using the independence of the $t^ie$ shows
that all coefficients vanish. The $dD$ vectors $g_{ij}$ thus form a
basis of $K^D$, contained in $K_\RR^D$ in the real case, and
$x^d=0$, $y^D=0$, $xy=yx$ give the relations required in
Lemma~\ref{lem:joining}. Let $R$ be the operator of that lemma, choose
$\varepsilon>0$ with $\varepsilon\norm R\le\tau$, and put
$S=x+\varepsilon R$. By Lemma~\ref{lem:joining}, $S$ is nilpotent with
cyclic vector $[e]_0$, and
\begin{equation}\label{eq:root}
 S^d=\varepsilon y .
\end{equation}
Moreover $\norm{S-x}\le\tau$ and $\norm S\le\norm t+\tau\le1$, and in
the real case $R$ and $S$ map $K_\RR^D$ into itself. This proves
\textup{(a)} and \textup{(d)}.

\emph{Proof of \textup{(b)}.} By \eqref{eq:real-companion},
$(y^dv)_0=(-t)^dv_0=0$ for every $v$, and
$y^d[b]_{D-1}=[t^db]_{D-1}=0$ for every $b\in K$. With \eqref{eq:root}
this gives
\begin{equation}\label{eq:end-slots}
 V_-S^{d^2}=0,\qquad S^{d^2}\iota_+=0 .
\end{equation}
Let $v,w$ be as in \textup{(b)}; then $v_0\ne0$ and $w_{D-1}\ne0$. By
the first identity in \eqref{eq:end-slots}, $v\notin\ran S^{d^2}$, so
the order $k$ of $v$ in the block $(K^D,S)$ is less than $d^2$. By the
second identity and \eqref{eq:chain-a}, the vector $[w_{D-1}]_{D-1}$
lies in $\ker S^{d^2}=\ran S^{dD-d^2}$. Since
$dD-d^2\ge d^2+2d\ge k+2$, \eqref{eq:chain-b} gives
\[
 [w_{D-1}]_{D-1}\in\ran S^{k+2}=\{Av:A\in\II(S)\}.
\]
For such an $A$ we have $\ip{Av}{w}=\norm{w_{D-1}}^2>0$. After division
by $\norm A$ this shows that
\[
 \varphi(v,w)=\max_{B\in\II_1(S)}\re\ip{Bv}{w}
\]
is positive. The function $\varphi$ is continuous, because
$\lvert\varphi(v,w)-\varphi(v',w')\rvert
 \le\norm{v-v'}\norm w+\norm{v'}\norm{w-w'}$, and the set of pairs
$(v,w)$ in \textup{(b)} is compact. Let $\mu$ be the minimum of
$\varphi$ on this set.

\emph{Proof of \textup{(c)}.} The identities
$x^2E_\pm=(Z^2\pm xZ)/2$ and the estimate $\norm{y-Z}\le2\tau$ suggest
the operators
\[
 W_\pm=\frac{y^2\pm Sy}2
      =\frac{\varepsilon^{-2}S^{2d}\pm\varepsilon^{-1}S^{d+1}}2
      \in\II(S),
\]
where we used \eqref{eq:root}. Since $x$, $y$, $S$ and $Z$ are
contractions, \eqref{eq:real-norms} gives
\[
 \norm{W_\pm-x^2E_\pm}
 \le\tfrac12\bigl(\norm{y^2-Z^2}+\norm{Sy-xZ}\bigr)
 \le\tfrac12\bigl(3\norm{y-Z}+\norm{S-x}\bigr)\le\tfrac72\,\tau,
\]
and $\norm{W_\pm}\le1$. Write $A_\pm=\sum_{i=2}^{d-1}a_i^\pm t^i$, so
that
\[
 C:=A_-\oplus0\oplus\cdots\oplus0\oplus A_+
   =\sum_{i=2}^{d-1}\bigl(a_i^-x^{i-2}\,x^2E_-+a_i^+x^{i-2}\,x^2E_+\bigr),
\]
and let $G_0\in\II(S)$ be obtained by replacing each
$x^{i-2}\,x^2E_\pm$ by $S^{i-2}W_\pm$. Since
$\norm{S^{i-2}-x^{i-2}}\le(i-2)\tau$, each replacement changes the
corresponding operator by at most $(i-2+7/2)\tau\le(7/4)i\tau$ in norm.
Summing and using \eqref{eq:L} for $A_-$ and $A_+$ gives
$\norm{G_0-C}\le\varrho$ with $\varrho=(7/2)L\tau$. For $d\le2$ all sums
are empty and $G_0=C=0$. Since $\norm C\le1$, the operator
$G=G_0/(1+\varrho)$ belongs to $\II_1(S)$, and
$\norm{G-C}\le2\varrho/(1+\varrho)\le7L\tau$.

\emph{Proof of \textup{(e)}.} Let $S_\lambda=x+\lambda\varepsilon R$.
By Lemma~\ref{lem:joining} with $c=\lambda\varepsilon$, the operator
$S_\lambda$ is nilpotent with cyclic vector $[e]_0$, and
$S_\lambda^{\,d}=\lambda\varepsilon\,y$. The bounds on $y$ are those of
\eqref{eq:real-norms}. Moreover $\norm{S_\lambda-x}\le\tau$, and the
proofs of \textup{(b)} and \textup{(c)} apply to $S_\lambda$ without
change, with $\lambda\varepsilon$ in place of $\varepsilon$: the
identities \eqref{eq:end-slots} hold because
$S_\lambda^{\,d^2}=(\lambda\varepsilon)^dy^d$, and
$W_\pm=(y^2\pm S_\lambda y)/2
 =\bigl((\lambda\varepsilon)^{-2}S_\lambda^{2d}
 \pm(\lambda\varepsilon)^{-1}S_\lambda^{d+1}\bigr)/2$ belongs to
$\II(S_\lambda)$.
\end{proof}

\subsection{Towers from a prescribed block}

\begin{proposition}[Iteration]\label{thm:real-seed}
Let $(K_0,t_0)$ be a block with $\norm{t_0}<1$ and let $\delta>0$.
There is a fast tower starting with this block such that
$\norm{t_n}<1$ for all $n$, and whose limit operator $T$ satisfies
\[
 \norm{T-\widehat t_0}<\delta,\qquad \norm T<1 .
\]
If $(K_0,t_0)$ is real, the tower is real. Moreover, at each step the
number $\tau_{n+1}$ can be chosen below any positive bound $b_n$ which
depends only on the tower up to level $n$, and the number of slots
$D_{n+1}$ can be chosen to be a power of $2$. Finally, for every complex
number $\lambda$ of modulus one there is such a tower, not necessarily
real, in which every block $(K_{n+1},t_{n+1})$ is obtained from
$(K_n,t_n)$ as in
Proposition~\textup{\ref{prop:real-step}(e)}, with this $\lambda$ and
with $\tau=\tau_{n+1}$.
\end{proposition}

\begin{proof}
Choose $0<\sigma<\min\{\delta,1-\norm{t_0}\}$ and put $\tau_0=\sigma$.
Suppose that the tower has been constructed up to level $n\ge0$, with
$\tau_j\le2^{-j}\sigma$ for $j\le n$ and
$\norm{t_n}\le\norm{t_0}+\sum_{j=1}^n\tau_j$. Choose $\tau_{n+1}>0$
with
\begin{equation}\label{eq:real-schedule}
 \tau_{n+1}\le\min\{b_n,\tau_n/2\},\qquad
 2d_n\tau_{n+1}\le2^{-nd_n},\qquad
 7L(t_n)\tau_{n+1}\le2^{-n-3}\min_{1\le j\le n}\mu_j ,
\end{equation}
the last condition being imposed only for $n\ge1$; take $b_n=1$ if no
bound is prescribed. Then
$\norm{t_n}+\tau_{n+1}\le\norm{t_0}+\sigma<1$, so
Proposition~\ref{prop:real-step} applies to $(K_n,t_n)$ with
$\tau=\tau_{n+1}$. Let $(K_{n+1},t_{n+1})$ and $\mu_{n+1}$ be the
block and the number that it provides, with $D_{n+1}$ its number of
slots, which can be taken to be a power of $2$, and put
$\Gamma_{n+1}=7L(t_n)\tau_{n+1}$. The induction
hypotheses hold at level $n+1$, and the new block is real if the old
one is.

Conditions \textup{(T1)}, \textup{(T2)}, \textup{(T3)} and
\textup{(T5)} hold by Proposition~\ref{prop:real-step} and
\eqref{eq:real-schedule}, and so does the first part of \textup{(T4)}.
For $k>n\ge1$, the third condition in \eqref{eq:real-schedule} at step
$k-1$ gives $\Gamma_k\le2^{-k-2}\mu_n$, whence
$\sum_{k>n}\Gamma_k\le\mu_n/4$. Finally
$\norm{T-\widehat t_0}\le\sum_{j\ge1}\tau_j\le\sigma<\delta$ and
$\norm T\le\norm{t_0}+\sigma<1$. For the last assertion, use
part~\textup{(e)} of Proposition~\ref{prop:real-step} at every step.
\end{proof}

\begin{corollary}\label{cor:real-seed}
Let $T$ be the limit operator of a fast real tower, and let $T_\RR$ be
its restriction to $H_\RR$. Then $T=(T_\RR)_\CC$ and
$T_\RR\in\Qtriv(H_\RR)$.
\end{corollary}
\begin{proof}
By \textup{(A4)} every $\widehat t_n$ maps $H_\RR$ into itself, hence
so does $T$, and $T=(T_\RR)_\CC$ because $H=(H_\RR)_\CC$. The rest
follows from Lemma~\ref{thm:tower} and $r(T_\RR)=r(T)$.
\end{proof}

\subsection{Proof of Theorem~\ref{thm:A}}

\emph{Reduction to a cyclic matrix.} Let $d=\dim K$. Choose a Jordan
basis of $K$ for $N$ over $\FF$, consisting of chains
$u,Nu,\ldots,N^{k-1}u$ with $N^ku=0$, and order the chains. Let $R$ be
the operator which maps the last vector of each chain, except the last
chain, to the first vector of the next chain, and the other basis
vectors to zero. For real $\eta\ne0$ the operator $N+\eta R$ maps each
basis vector to a non-zero multiple of the next one and the last basis
vector to zero. It is therefore nilpotent and cyclic, and it tends to
$N$ as $\eta\to0$.

\emph{The tower.} Choose $0<\varepsilon<\delta/2$, with
$\varepsilon<\norm N/2$ if $N\ne0$, and a cyclic nilpotent $N'$ on $K$
with $\norm{N'-N}<\varepsilon/2$. Put $c=1+\norm{N'}$ and
$t_0=N'_\CC/c$ on $K_0=K_\CC$. A cyclic vector of $N'$ is cyclic for
$N'_\CC$, so $(K_0,t_0)$ is a block, with $\norm{t_0}<1$; if $\FF=\RR$
it is a real block with real subspace $K$. Apply
Proposition~\ref{thm:real-seed} to this block, with $\varepsilon/(2c)$
in place of $\delta$ and with the bounds
\[
 b_n=\frac{a_{d_n}}{2d_n(2c)^{d_n}},
\]
which depend only on $d_n=\dim K_n$. Let $T'$ be the limit operator of
the resulting fast tower and $W_0$ the unitary of Lemma~\ref{lem:Wn}.
The operator $W_0^*(cT')W_0$ acts on $K_\CC\otimes\ell^2(\NN,\CC)$. If
$\FF=\CC$ let $T_0$ be this operator. If $\FF=\RR$ the tower is real,
$W_0$ maps $K\otimes\ell^2(\NN,\RR)=H$ onto the real subspace of the limit
space, and we let $T_0$ be the restriction of $W_0^*(cT')W_0$ to $H$.
In both cases $(T_0)_\CC=W_0^*(cT')W_0$, and $T_0\in\Qtriv(H)$ by
Lemma~\ref{thm:tower} and Corollary~\ref{cor:real-seed}. Since
$W_0^*(c\,\widehat t_0)W_0=N'_\CC\otimes I$,
\[
 \norm{T_0-N\otimes I}\le c\norm{T'-\widehat t_0}+\norm{N'-N}
 <\varepsilon .
\]

\emph{Normalisation.} Put $s=1$ if $N=0$ and $s=\norm N/\norm{T_0}$
otherwise, and let $T=sT_0$. If $N\ne0$, then
$\norm{T_0}>\norm N-\varepsilon>\norm N/2$, so $0<s<2$,
$\norm T=\norm N$, and
$\lvert s-1\rvert\,\norm{T_0}=\bigl\lvert\norm N-\norm{T_0}\bigr\rvert
 <\varepsilon$. In both cases
\[
 \norm{T-N\otimes I}\le\norm{T_0-N\otimes I}
     +\lvert s-1\rvert\,\norm{T_0}<2\varepsilon<\delta .
\]
Multiplication by $s>0$ changes neither the invariant subspaces nor
quasinilpotence, so $T\in\Qtriv(H)$ and \textup{(a)} holds. By
\eqref{eq:ref-tail}, since $T'$ and $\widehat t_n$ are contractions,
\[
 \norm{T^{d_n}}=(sc)^{d_n}\norm{T'^{\,d_n}}
   \le(2c)^{d_n}\,2d_n\tau_{n+1}\le a_{d_n}.
\]
The integers $d_n$ increase strictly, because $d_{n+1}=D_{n+1}d_n$, and
$d_0=\dim K$. This is \textup{(d)}.

\emph{Amplifications, essential norms and quasidiagonality.} Let $B_n$
be the operator obtained from $sc\,\widehat t_n$ in the same way as $T$
from $scT'$, so that $\norm{T-B_n}\to0$. By Lemma~\ref{lem:Wn}, the
operator $\widehat t_n$ is unitarily equivalent to $t_n\otimes I$, and
in the real case its restriction to the real subspace is unitarily
equivalent over $\RR$ to the amplification of the real matrix
$t_n|_{K_{n,\RR}}$. Hence $B_n$ is unitarily equivalent over $\FF$
to $M_n\otimes I$, where $M_n$ is the nilpotent matrix $sc\,t_n$ if
$\FF=\CC$ and $sc\,t_n|_{K_{n,\RR}}$ if $\FF=\RR$. It has size $d_n$
and it is cyclic, in the real case because a real block has a cyclic
vector in its real subspace; thus it is similar to a single Jordan
cell. This is the first assertion of \textup{(b)}. For a matrix $M$ over $\FF$ one has
$\norm{M\otimes I}_{\ess}=\norm M$: if $u$ is a unit vector with
$\norm{Mu}=\norm M$, the vectors $u\otimes\delta_k$ tend weakly to
zero, so $\norm{(M\otimes I-K')(u\otimes\delta_k)}\to\norm M$ for every
compact $K'$. The norm and the essential norm are $1$-Lipschitz
functions of the operator, and they are invariant under unitary
equivalence, so $\norm T_{\ess}=\norm T$, and
the same argument applies to $T_\CC$. Next,
the projections $P_n$ of the limit space commute with $\widehat t_n$,
so $\norm{P_nT'-T'P_n}\le2\norm{T'-\widehat t_n}\to0$. They have finite
rank, increase strongly to $I$, and in the real case map the real subspace
into itself. Transporting them by $W_0$ shows that $T_\CC$ and $T$ are
quasidiagonal. This completes the proof of \textup{(b)}.

\emph{The generated algebra.} Let $p$ be a polynomial over $\FF$ in two
non-commuting variables. Then $p(B_n,B_n^*)$ is unitarily equivalent
to $p(M_n,M_n^*)\otimes I$, so its essential norm equals its norm.
Since $p(B_n,B_n^*)\to p(T,T^*)$ in norm, the same holds for
$p(T,T^*)$, and then for every element of $C^*_\FF(I,T)$, because these
elements are norm limits of operators $p(T,T^*)$. A compact operator
has essential norm zero, so $C^*_\FF(I,T)$ contains no non-zero compact
operator. Finally, $M_n\otimes I_{\ell^2}$ is unitarily equivalent
to $(M_n\otimes I_{\ell^2})\otimes I_{\ell^2}$. Hence there are
unitaries $Y_n:H\to H\otimes\ell^2$ with
$Y_nB_nY_n^{-1}=B_n\otimes I$, and
\[
 \norm{Y_nTY_n^{-1}-T\otimes I}\le2\norm{T-B_n}\longrightarrow0 .
\]
Thus $T\otimes I_{\ell^2}\sim_aT$, and $T\sim_aT\otimes I_{\ell^2}$
because the relation $\sim_a$ is symmetric. If $A\sim_aB$ with
unitaries $W_n$, then $A\oplus A\sim_aB\oplus B$ with the unitaries
$W_n\oplus W_n$. As $T\otimes I_{\ell^2}$ is unitarily equivalent to
the direct sum of two copies of itself, we obtain
\[
 T\oplus T\sim_a(T\otimes I_{\ell^2})\oplus(T\otimes I_{\ell^2})
 \sim_aT\otimes I_{\ell^2}\sim_aT ,
\]
and $T\sim_aT\oplus T$ by symmetry and transitivity. This proves
\textup{(c)}. \qed

\subsection{Examples in a UHF algebra}

The construction can be arranged so that all its operators belong to
the UHF algebra of type $2^\infty$ over $\FF$ (the real UHF algebra if
$\FF=\RR$), in its infinite tensor product
representation with respect to the product vector
$e_1\otimes e_1\otimes\cdots$. The representation matters for the
statement: in the direct sum of two copies of this representation,
every element of the algebra leaves the first summand invariant. Let
$e_1,e_2$ be the standard basis of $\FF^2$, let $H_k=(\FF^2)^{\otimes
k}$, embedded in $H_{k+1}$ by $u\mapsto u\otimes e_1$, and let
$H_\infty$ be the completion of $\bigcup_kH_k$. An operator $A$ on
$H_k$ acts on $H_\infty$ as $A\otimes I$, that is, as
$A\otimes I_{(\FF^2)^{\otimes(m-k)}}$ on $H_m$ for $m\ge k$. Let
$\cU\subset\BB(H_\infty)$ be the norm closure of the union of the
algebras $\BB(H_k)\otimes I$, $k\ge1$.

\begin{proposition}\label{prop:UHF}
Let $N$ be a nilpotent operator on $H_k$, let $\delta>0$, and let
$(a_j)_{j\ge1}$ be a sequence of positive numbers. There is an operator
$T\in\cU\cap\Qtriv(H_\infty)$ which has the properties
\textup{(a)}--\textup{(d)} of Theorem~\textup{\ref{thm:A}}, with $H_k$
and $H_\infty$ in place of $K$ and $H$. In particular
$\norm{T-N\otimes I}<\delta$.
\end{proposition}
\begin{proof}
We repeat the proof of Theorem~\ref{thm:A} with $K=H_k$, using a tower
in which every number of slots is a power of $2$, say $D_n=2^{p_n}$;
this is possible by Proposition~\ref{thm:real-seed}. For each $n\ge1$ choose a
real orthogonal map $o_n$ of $\RR^{D_n}$ onto $(\RR^2)^{\otimes p_n}$
with $o_nh_n=e_1^{\otimes p_n}$, where $h_n=(1,0,\ldots,0,1)/\sqrt2$,
and extend it to a unitary of the complexifications. Put $k_0=k$,
$k_n=k_{n-1}+p_n$, let $\omega_0$ be the identity of
$K_0=(H_k)_\CC$, and let $\omega_n=\omega_{n-1}\otimes o_n$, a unitary
of $K_n=K_{n-1}\otimes\CC^{D_n}$ onto $(H_{k_n})_\CC$. Since the
inclusion of $K_{n-1}$ in $K_n$ is $u\mapsto u\otimes h_n$, the maps
$\omega_n$ are compatible with the inclusions and define a unitary
$\Omega$ of the limit space of the tower onto $(H_\infty)_\CC$, which
satisfies $\Omega\widehat A\,\Omega^*=(\omega_nA\omega_n^*)\otimes I$
for $A\in\BB(K_n)$ and which, if $\FF=\RR$, maps the real subspace onto
$H_\infty$. Use $\Omega^*$ in place of $W_0$ in the proof of
Theorem~\ref{thm:A}. The operators $B_n$ of that proof now belong to
$\BB(H_{k_n})\otimes I$, so their norm limit $T$ belongs to $\cU$, and
the rest of the proof is unchanged.
\end{proof}

\section{Invariant subspaces of complexifications}\label{sec:real-complex}

This section contains the proofs of Proposition~\ref{prop:banach} and
of Theorem~\ref{thm:C}, followed by three remarks.

\subsection{Complex operators regarded as real operators}\label{sec:realification}

Let $X$ be a complex Banach space. Every invariant subspace of an
operator $D$ on $X$ is an invariant subspace of $D_\rl$, but $D_\rl$
may have invariant subspaces which are not complex subspaces of $X$.
The following lemma shows that this does not happen if the spectrum of
$D$ lies in the open upper half-plane $\Cp$.

\begin{lemma}[Recovering the complex structure]\label{lem:nonreal-translate}
Let $D$ be an operator on a complex Banach space $X$ with
$\sigma(D)\subset\Cp$. Then there are polynomials $q_n$ with real
coefficients such that $\norm{q_n(D)-iI}\to0$. Consequently every
closed real-linear subspace of $X$ which is invariant under $D$ is a
complex subspace; in other words, $\Lat(D_\rl)=\Lat(D)$.
\end{lemma}
\begin{proof}
Choose a closed rectangle $\Pi\subset\Cp$ whose interior contains
$\sigma(D)$, and let $\widetilde\Pi=\{\bar z:z\in\Pi\}$. The complement
of $\Pi\cup\widetilde\Pi$ is connected, and the function $f$ equal to
$i$ near $\Pi$ and to $-i$ near $\widetilde\Pi$ is holomorphic in a
neighbourhood of $\Pi\cup\widetilde\Pi$. By Runge's theorem there are
polynomials $p_n$ converging to $f$ uniformly on
$\Pi\cup\widetilde\Pi$. Since $\overline{f(\bar z)}=f(z)$, the
polynomials $q_n(z)=\bigl(p_n(z)+\overline{p_n(\bar z)}\bigr)/2$ also
converge to $f$ uniformly on $\Pi\cup\widetilde\Pi$, and they have
real coefficients. By the Cauchy integral formula on the boundary of
$\Pi$,
\[
 q_n(D)-iI=\frac1{2\pi i}\oint_{\partial\Pi}(q_n(z)-i)(zI-D)^{-1}\,dz
 \longrightarrow0
\]
in norm. A closed real-linear subspace invariant under $D$ is
invariant under the operators $q_n(D)$, which are real-linear
combinations of powers of $D$, and therefore under their limit $iI$.
\end{proof}

We now describe the complexification of an operator of the form
$D_\rl$. Let $J=(iI)_\rl$ be the multiplication by $i$, regarded as an
operator on $X_\rl$. Then $J^2=-I$, and $J$ commutes with $D_\rl$ for
every operator $D$ on $X$. If $X$ is a Hilbert space, then $J$ is
orthogonal. In the complexification
$(X_\rl)_\CC=X_\rl\oplus iX_\rl$ the letter $i$ denotes the new
imaginary unit, and the multiplication by the imaginary unit of $X$ is
always written as $J$; thus, for $x\in X_\rl$, the vectors $iJx$ and
$-x$ of $(X_\rl)_\CC$ are different.

\begin{lemma}[The complexification of $D_\rl$]\label{lem:graphs}
Let $D$ be an operator on a complex Banach space $X$, and let
$T=D_\rl$. The operators $\Pi_\pm=(I\mp iJ_\CC)/2$ on $(X_\rl)_\CC$
are complementary idempotents which commute with $T_\CC$; they are
orthogonal projections if $X$ is a Hilbert space. Their ranges are the
graphs of $\mp J$,
\[
 X^\pm=\ker(J_\CC\mp iI)=\{x\mp iJx:x\in X_\rl\},
\]
and $\gamma X^+=X^-$. The maps $\Psi_\pm:X\to X^\pm$,
$\Psi_\pm x=x\mp iJx$, are bijective and bicontinuous, $\Psi_+$ is
complex-linear, $\Psi_-$ is conjugate-linear, and
\[
 T_\CC\Psi_\pm=\Psi_\pm D .
\]
Consequently $M\mapsto\Psi_\pm(M)$ is a bijection of $\Lat(D)$ onto the
set of invariant subspaces of $T_\CC$ which are contained in $X^\pm$,
and the spectra of the restrictions of $T_\CC$ to $X^+$ and to $X^-$
are $\sigma(D)$ and its mirror image $\{\bar z:z\in\sigma(D)\}$. In
particular $X^+$ and $X^-$ are non-trivial invariant subspaces of
$T_\CC$, for every operator $D$ on $X\ne\{0\}$.
\end{lemma}
\begin{proof}
Since $J_\CC^2=-I$ and $J_\CC$ commutes with $T_\CC$, the operators
$\Pi_\pm$ are idempotents which commute with $T_\CC$, and
$\Pi_++\Pi_-=I$. If $X$ is a Hilbert space, then $J_\CC$ is unitary,
$J_\CC^*=J_\CC^{-1}=-J_\CC$, and $\Pi_\pm$ are self-adjoint. We have
$J_\CC\Pi_\pm=\pm i\,\Pi_\pm$, and $\Pi_\pm\xi=\xi$ if
$J_\CC\xi=\pm i\xi$; thus the range of $\Pi_\pm$ is
$\ker(J_\CC\mp iI)$. For $x,y\in X_\rl$ the equation
$J_\CC(x+iy)=\pm i(x+iy)$ means that $Jx=\mp y$ and $Jy=\pm x$, that
is, $y=\mp Jx$. This gives the description of $X^\pm$ as a graph, and
$\gamma(x-iJx)=x+iJx$.

The map $\Psi_\pm$ is real-linear and bounded, it maps $X$ onto
$X^\pm$, and its inverse is the restriction to $X^\pm$ of the bounded
map $x+iy\mapsto x$. For $x\in X$ we have
$\Psi_\pm(Jx)=Jx\pm ix=\pm i\,\Psi_\pm x$, so $\Psi_+$ is
complex-linear and $\Psi_-$ is conjugate-linear, and
\[
 T_\CC\Psi_\pm x=Tx\mp iTJx=Tx\mp iJTx=\Psi_\pm Dx .
\]
Hence $\Psi_\pm$ maps the closed complex subspaces of $X$ which are
invariant under $D$ onto the closed complex subspaces of $X^\pm$ which
are invariant under $T_\CC$. The same relation gives
$(T_\CC-zI)\Psi_+=\Psi_+(D-zI)$ and
$(T_\CC-\bar zI)\Psi_-=\Psi_-(D-zI)$ for $z\in\CC$, whence the
assertion on the spectra.
\end{proof}

\begin{proof}[Proof of Proposition~\ref{prop:banach}]
Let $D'=D+iaI$, so that $T=D'_\rl$. Since $a$ is larger than the
spectral radius of $D$, the spectrum $\sigma(D')=\sigma(D)+ia$ lies in
$\Cp$. By Lemma~\ref{lem:nonreal-translate},
$\Lat(T)=\Lat(D')=\Lat(D)$, so $T$ has no non-trivial invariant
subspace. Clearly $J^2=-I$ and $TJ=JT$.

Let $q_n$ be the polynomials with real coefficients given by
Lemma~\ref{lem:nonreal-translate} for $D'$. Then $q_n(T)\to J$ in
norm, and therefore $q_n(T_\CC)=q_n(T)_\CC\to J_\CC$ in norm. Let
$\cM$ be an invariant subspace of $T_\CC$. It is invariant under
$J_\CC$, hence under the idempotents $\Pi_\pm$ of
Lemma~\ref{lem:graphs}, so $\cM$ is the direct sum of
$\Pi_+\cM=\cM\cap X^+$ and $\Pi_-\cM=\cM\cap X^-$. These are invariant
subspaces of $T_\CC$ contained in $X^+$ and in $X^-$. By
Lemma~\ref{lem:graphs}, applied to $D'$, each of them is zero or the
whole of $X^\pm$, because $\Lat(D')$ is trivial. Hence $\cM$ is one of
the four subspaces $\{0\}$, $X^+$, $X^-$ and $(X_\rl)_\CC$, and these
are invariant subspaces of $T_\CC$. By the same lemma, the spectra of
the restrictions of $T_\CC$ to $X^+$ and to $X^-$ are $\sigma(D)+ia$
and its mirror image in the real axis; these sets are disjoint, so
$X^+$ and $X^-$ are the spectral subspaces of $T_\CC$ for the parts of
its spectrum in the upper and in the lower half-plane.
\end{proof}

\subsection{Proof of Theorem~\ref{thm:C}}

For a quasinilpotent operator $D$, the operator $iI$ is not a norm
limit of polynomials in $D$ with real coefficients
(Section~\ref{sec:intro-real}), so the proof of
Lemma~\ref{lem:nonreal-translate} does not apply. We use instead a
quasinilpotent operator $T$ for which $iT^2$ is a limit of such
polynomials in the strong operator topology. It is obtained by the
construction of Section~\ref{sec:real-transfer}, with the non-real
phase $\lambda=e^{i\pi/4}$ in the joining of chains.

The idea is the following. By
Proposition~\textup{\ref{prop:real-step}(e)}, the blocks of the tower
can be chosen such that a positive multiple of $t_{n+1}^{\,d_n}$ is
equal to $\lambda y_{n+1}$, where $y_{n+1}$ is an operator close to
$Z_{n+1}=(t_n\otimes I)(E_+-E_-)$. The operator $Z_{n+1}$
has opposite signs in the two end slots, and it maps the copy
$\iota_{n+1}K_n$ of $K_n$ in $K_{n+1}$ into its orthogonal complement.
Its square, however, is $(t_n^2\otimes I)(E_++E_-)$, which acts as
$t_n^2$ on this copy of $K_n$, and squaring also turns the phase
$\lambda$ into $i$. Thus a positive multiple of $t_{n+1}^{\,2d_n}$ is
close to $i\,t_n^2$ on $K_n$, and in the limit positive multiples of
$T^{2d_n}$ converge strongly to $iT^2$.

\begin{proof}[Proof of Theorem~\ref{thm:C}]
\emph{The tower.} Let $\lambda=e^{i\pi/4}$, so that $\lambda^2=i$. By
the last assertion of Proposition~\ref{thm:real-seed} there is a fast
tower, starting with the zero block on $K_0=\CC$, in which
\begin{equation}\label{eq:phase}
 t_{n+1}^{\,d_n}=\lambda\varepsilon_{n+1}y_{n+1},\qquad
 \norm{y_{n+1}}\le1,\qquad\norm{y_{n+1}-Z_{n+1}}\le2\tau_{n+1}
 \qquad(n\ge0),
\end{equation}
with numbers $\varepsilon_{n+1}>0$, operators $y_{n+1}$ on $K_{n+1}$,
and $Z_{n+1}=(t_n\otimes I_{D_{n+1}})(E_+-E_-)$. Let $T$ be its limit
operator. In this proof the limit space of the tower, a separable
infinite-dimensional complex Hilbert space, is denoted by $X$, and the
letter $H$ is kept for the real Hilbert space $X_\rl$. By
Lemma~\ref{thm:tower}, $T$ is quasinilpotent and $\Lat(T)=\{0,X\}$. In
particular $T\ne0$, and $T$ is injective because its kernel is an
invariant subspace. The projections $P_n$ of the limit space commute
with $\widehat t_n$, so
$\norm{P_nT-TP_n}\le2\norm{T-\widehat t_n}\to0$.

\emph{Polynomials with real coefficients.} Let
$p_n(z)=\varepsilon_{n+1}^{-2}z^{2d_n}$. By \eqref{eq:phase},
\[
 A_n:=p_n(t_{n+1})=\lambda^2y_{n+1}^2=i\,y_{n+1}^2 .
\]
This operator has norm at most one and belongs to $\II(t_{n+1})$,
because $2d_n\ge2$; thus $A_n\in\II_1(t_{n+1})$. Since
$2d_n<d_{n+1}$, the polynomial $q_{A_n}$ of
Section~\ref{sec:background} is $p_n$, and \eqref{eq:ref-transfer}
gives
\begin{equation}\label{eq:pn-transfer}
 \norm{p_n(T)-\widehat{A_n}}\le\Gamma_{n+2} .
\end{equation}
In particular the operators $p_n(T)$ are uniformly bounded. Let
$u\in K_n$. In $K_{n+1}$ the vector $u$ is $\iota_{n+1}u$, and
$Z_{n+1}^2\iota_{n+1}u=\iota_{n+1}t_n^2u$, because
$Z_{n+1}^2=(t_n^2\otimes I)(E_++E_-)$ and
$E_\pm\iota_{n+1}=\iota_\pm/\sqrt2$. Hence, in $X$,
\[
 \widehat{A_n}u=i\,y_{n+1}^2u,\qquad
 \norm{y_{n+1}^2u-\widehat t_n^{\,2}u}
 \le\norm{y_{n+1}^2-Z_{n+1}^2}\,\norm u\le4\tau_{n+1}\norm u ,
\]
where we used \eqref{eq:phase} and $\norm{Z_{n+1}}\le1$. Moreover
$\norm{\widehat t_n^{\,2}-T^2}\le2\norm{\widehat t_n-T}\le4\tau_{n+1}$
by \eqref{eq:ref-tail}. With \eqref{eq:pn-transfer} we obtain
\[
 \norm{p_n(T)u-iT^2u}\le(\Gamma_{n+2}+8\tau_{n+1})\norm u
 \qquad(u\in K_n).
\]
The spaces $K_n$ increase and their union is dense in $X$, the right
side tends to zero, and the $p_n(T)$ are uniformly bounded. Therefore
\begin{equation}\label{eq:strong}
 p_n(T)\longrightarrow iT^2\qquad\text{strongly on}\ X .
\end{equation}

\emph{The invariant subspaces of $A$.} Let $H=X_\rl$, let $A=T_\rl$,
and let $J=(iI)_\rl$ be the multiplication by $i$, as in
Section~\ref{sec:realification}. Then $J$ is orthogonal, $J^2=-I$ and
$AJ=JA$. The operator $A$ is quasinilpotent, and it is quasidiagonal
because the $P_n$ are orthogonal projections of finite rank on $H$.
Since the $p_n$ have real coefficients, $p_n(A)$ is the map $p_n(T)$,
and by \eqref{eq:strong}
\begin{equation}\label{eq:strong-real}
 p_n(A)\longrightarrow JA^2\qquad\text{strongly on}\ H .
\end{equation}
Let $M\ne\{0\}$ be a subspace of $H$ which is invariant under $A$.
Then $M$ is invariant under $JA^2$. The subspace $M\cap JM$ is
invariant under $J$, because $J^2M=M$, and under $A$; in other words
it is a closed complex subspace of $X$ which is invariant under $T$.
It is not zero: for $0\ne x\in M$ the vector $A^2x\ne0$ belongs to
$M$, and $A^2x=J(-JA^2x)$ belongs to $JM$. Hence $M\cap JM=X$ and
$M=H$. This proves $A\in\Ltriv(H)$.

\emph{The invariant subspaces of $A_\CC$.} Let $U=A_\CC$. We apply
Lemma~\ref{lem:graphs} to $D=T$; then $X^\pm=H^\pm$. By that lemma,
$H^+$ and $H^-$ are invariant subspaces of $U$, the operators
$\Pi_\pm=(I\mp iJ_\CC)/2$ are the orthogonal projections onto them,
and the only invariant subspaces of $U$ contained in $H^\pm$ are
$\{0\}$ and $H^\pm$, because $\Lat(T)$ is trivial.

Now let $\cM$ be an invariant subspace of $U$. By
\eqref{eq:strong-real}, $p_n(U)=p_n(A)_\CC\to(JA^2)_\CC=J_\CC U^2$
strongly. Hence $\cM$ is invariant under $J_\CC U^2$, and therefore
under $U^2\Pi_+$ and $U^2\Pi_-$, since
$U^2\Pi_\pm=(U^2\mp iJ_\CC U^2)/2$. If $\cM$ is not contained in
$H^-$, choose $\xi\in\cM$ with $\Pi_+\xi\ne0$. Then $U^2\Pi_+\xi$ is a
non-zero vector of $\cM\cap H^+$, because $U$ is injective. As
$\cM\cap H^+$ is an invariant subspace of $U$ contained in $H^+$, it
is equal to $H^+$. In the same way $H^-\subset\cM$ if $\cM$ is not
contained in $H^+$. Hence $\cM$ is one of the four subspaces $\{0\}$,
$H^+$, $H^-$, $H_\CC$.

Finally, every separable infinite-dimensional real Hilbert space is
isometrically isomorphic to $H$.
\end{proof}

\subsection{Remarks}

\begin{remark}[Further properties of the operator of Theorem~\ref{thm:C}]\label{rem:more}
The operator $A$ constructed in the proof of Theorem~\ref{thm:C}
shares several properties of the operators of Theorem~\ref{thm:A}. By
Lemma~\ref{lem:Wn}, the operators $\widehat t_n$, which converge to $T$
in norm, are unitarily equivalent to $t_n\otimes I$. Hence $A$ is the
norm limit of the operators $(\widehat t_n)_\rl$, and
$(\widehat t_n)_\rl$ is unitarily equivalent over $\RR$ to
$(t_n)_\rl\otimes I$, where $(t_n)_\rl$ is a nilpotent real matrix of
size $2d_n$. The arguments in the proof of
Theorem~\ref{thm:A}\textup{(b)} and~\textup{(c)} therefore show that
$\norm Y_{\ess}=\norm Y$ for every $Y\in C^*_\RR(I,A)$, that
$\norm{A_\CC}_{\ess}=\norm A$, and that
$A\sim_aA\otimes I_{\ell^2}\sim_aA\oplus A$.

Moreover, the proof of Theorem~\ref{thm:C} applies to every fast tower
as in the last assertion of Proposition~\ref{thm:real-seed}, with
$\lambda=e^{i\pi/4}$, whatever its first block is. Let $N$ be a
nilpotent complex matrix on a space $K$, let $\delta>0$, and let
$(a_k)_{k\ge1}$ be a sequence of positive numbers. If the first block
and the bounds $b_n$ are chosen as in the proof of
Theorem~\ref{thm:A}, one obtains in the same way an operator $A$ on
the real Hilbert space $(K\otimes\ell^2(\NN,\CC))_\rl$ which has the
properties stated in Theorem~\ref{thm:C} and satisfies
$\norm{A-(N\otimes I)_\rl}<\delta$ and $\norm{A^{d_n}}\le a_{d_n}$ for
every $n\ge0$.
\end{remark}

\begin{remark}[Minimal invariant subspaces]
Let $T$ be an operator without non-trivial invariant subspaces on a
real Hilbert or Banach space $H$. As recalled in
Section~\ref{sec:intro-real}, every non-trivial invariant subspace of
$T_\CC$ is the graph of a closed operator $S$ with dense domain
$\Omega$. The operator $S$ is bounded if and only if $\Omega=H$, and
then its graph is a minimal non-zero invariant subspace of
$T_\CC$~\cite[Lemma~4]{AAST}. Problem~I of~\cite{AAST} asks whether
$T_\CC$ always has a minimal non-zero invariant subspace. For the real
operators of Theorem~\ref{thm:A} the whole space $H_\CC$ is minimal,
and for the operators of Proposition~\ref{prop:banach} and of
Theorem~\ref{thm:C} the graphs of $-J$ and of $J$ are minimal. We do
not know whether there is an operator $T$ without non-trivial
invariant subspaces on a real Hilbert space $H$ such that $T_\CC$ has
a non-trivial invariant subspace, but $T$ commutes with no operator
$S\in\BB(H)$ with $S^2=-I$. For such an operator, every non-trivial
invariant subspace of $T_\CC$ would be the graph of an unbounded
operator.
\end{remark}

\begin{remark}[Commutants]
Let $A$, $J$ and $T$ be the operators constructed in the proof of
Theorem~\ref{thm:C}. Every operator $B\in\BB(H)$ which commutes with
$A$ commutes with $J$. Indeed, $B$ commutes with the operators
$p_n(A)$ of \eqref{eq:strong-real}, hence with their strong limit
$JA^2$, and so $BJA^2=JA^2B=JBA^2$. The closure of the range of $A^2$
is a non-zero invariant subspace of $A$, so $A^2$ has dense range, and
$BJ=JB$. Thus the commutant of $A$ consists of the operators $B_\rl$,
where $B$ is an operator on $X$ which commutes with $T$.

Abramovich, Aliprantis, Sirotkin and Troitsky conjectured that, for an
operator without non-trivial closed invariant subspaces on a real or
complex Banach space, the commutant is the closure in the weak
operator topology of the algebra of polynomials in the
operator~\cite[Conjecture~16]{AAST}. For the operator $T$ of
Proposition~\ref{prop:banach}, $J$ is even a norm limit of polynomials
in $T$ with real coefficients. For the operator $A$ of
Theorem~\ref{thm:C}, let $\mathcal W$ be the closure in the weak
operator topology of the algebra of polynomials in $A$ with real
coefficients. This algebra is a convex set, so $\mathcal W$ is also its
closure in the strong operator topology. The operator $J$ belongs to
the commutant of $A$, and $JA^2\in\mathcal W$ by
\eqref{eq:strong-real}, but we do not know whether $J\in\mathcal W$.
If $J\notin\mathcal W$, then $A$ is a counterexample to the conjecture
on a real Hilbert space. Suppose now that $J\in\mathcal W$. Since
multiplication is separately continuous in the weak operator
topology, $\mathcal W$ is an algebra, so it contains the operators
$p(A)+Jq(A)=(p(T)+iq(T))_\rl$ for all polynomials $p$, $q$ with real
coefficients. Since the weak
operator topologies of $\BB(H)$ and of $\BB(X)$ coincide on the
operators of the form $B_\rl$, because
$\ip{Bx}{y}=\re\ip{Bx}{y}+i\re\ip{Bx}{iy}$, it follows that $\mathcal W$
consists of the operators $B_\rl$ with $B$ in the closure, in the weak
operator topology, of the algebra of polynomials in $T$. In this case
the conjecture holds for $A$ if and only if it holds for $T$.
\end{remark}

\subsection*{AI disclosure}
Large language models were used to
understand the counterexample to the invariant subspace problem and to
explore and improve modifications of this construction. They were
also used at the writing and proofreading stages of this manuscript.
The author takes full responsibility for all claims and arguments in
the paper.

\subsection*{Acknowledgements}
I would like to thank several colleagues at the University of Reading
for providing access to advanced versions of large language models,
with special thanks to Michael Levitin for his help. This work was
supported by the CDP C2EMPI and its institutional partners through the
project R-CDP-24-004-C2EMPI and by the EU COST network
OC-2025-1-28418.

\end{document}